\documentclass[11pt,reqno]{amsart}
\usepackage{amsmath,amsxtra,latexsym,amsthm,amssymb,amscd,pb-diagram}
\usepackage{mathrsfs,mathabx,amsfonts}
\usepackage[colorlinks=true,linkcolor=red,citecolor=blue]{hyperref}
\usepackage[margin=1in]{geometry}
\usepackage{bm}
\usepackage{color}
\usepackage{makecell,multirow,diagbox}
\usepackage{mathtools}
\usepackage[mathlines]{lineno}
\usepackage{verbatim} 
\usepackage{graphicx}
\usepackage{epsfig}
\usepackage{enumitem}
\usepackage{silence}
\newtheorem{definition}{Definition}[section]
\newtheorem{theorem}{Theorem}[section]
\newtheorem{proposition}{Proposition}[section]
\newtheorem{lemma}{Lemma}[section]
\newtheorem{corollary}{Corollary}[section]
\newtheorem{remark}{Remark}[section]

\makeatletter
\def\@settitle{\begin{center}\Large\bfseries\@title\end{center}}
\makeatother

\begin{document} 
\title[Nakao's problem]{The critical curve of Nakao's problem in two space dimensions}

\thanks{$^*$\textit{Corresponding author:} Duc An Phan}

\maketitle
\centerline{\textbf{Duc An Phan}}
{\footnotesize
	\centerline{Department of Mathematics, Banking Academy of Vietnam}
	\centerline{12 Chua Boc, Kim Lien, Hanoi, Vietnam}
	\centerline{Email: anpd@hvnh.edu.vn}}

\begin{abstract}
In this paper, we study the weakly coupled system $u_{tt}-\Delta u+u_t=|v|^p$, $v_{tt}-\Delta v=|u|^q$ in $\mathbb{R}^2$ with $p,q>1$ and smooth, compactly supported data $\varepsilon(u_0,u_1,v_0,v_1)$. We determine the critical curve $q=q_c(p)$ given by
$$
p+1=\big(pq_c(p)-2\big)\min\Big\{\frac{p-1}{2}, \frac{p}{4}, 1\Big\}.
$$
For fixed initial data and $q>q_c(p)$, we prove the existence of a unique global continuous mild solution for all sufficiently small $\varepsilon>0$. To this end, we derive weighted pointwise estimates for the two Duhamel integrals. If $1<q\leq q_c(p)$, $u_0=v_0=0$, $u_1,v_1\geq0$ and $v_1\not\equiv0$, we show that no global weak solution exists for any $\varepsilon>0$. Consequently, the maximal mild solution blows up in finite time. To prove nonexistence, we compare the pointwise lower bounds obtained by iteration with an integral upper bound derived by the test function method.
\end{abstract}

\tableofcontents

\section{Introduction}

\subsection{Background and previous results}

For $p,q>1$ and $\varepsilon>0$, we consider the Cauchy problem
\begin{equation}\label{N}
\begin{cases}
u_{tt}-\Delta u+u_t=|v|^p,\quad v_{tt}-\Delta v=|u|^q, & t>0, x\in\mathbb{R}^2,\\
(u,u_t)(0)=\varepsilon(u_0,u_1),\quad (v,v_t)(0)=\varepsilon(v_0,v_1), & x\in\mathbb{R}^2.
\end{cases}
\end{equation}

M. Nakao posed the problem of determining the critical curve for the weakly coupled system \eqref{N}. This curve separates the region in the $(p,q)$-plane where solutions exist globally for sufficiently small initial data from the region where finite-time blow-up occurs even for arbitrarily small initial data satisfying suitable positivity assumptions.

In one space dimension, Wakasugi \cite{Wakasugi} proved the blow-up of solutions for all $p,q>1$ under suitable positivity assumptions on the initial data. In the case of two space dimensions, by using the test function method, the same author showed that solutions to \eqref{N} blow up in finite time if
$$
q\leq\frac{3}{p-1} \quad \text{ or } \quad q\leq1+\frac{2}{p},
$$
provided that the initial data belong to the energy space, are compactly supported and satisfy
$$
\int_{\mathbb{R}^2}(u_0+u_1)(x) dx>0,\quad \int_{\mathbb{R}^2}v_1(x) dx>0
$$
(see also \cite[Proposition 2.4]{KitaKusaba}).

Later, Chen and Reissig \cite[Theorem 2.1]{ChenReissig} considered the Cauchy problem \eqref{N} with nonnegative and compactly supported initial data. Under the nontriviality assumptions on the initial data stated in the cited theorem, they proved the finite-time blow-up of energy solutions and derived upper bounds for the lifespan whenever
$$
q<\frac{3}{p-1} \quad \text{ or } \quad q<\frac{5}{p}+\frac{2}{p^2} \quad \text{ or } \quad q<1+\frac{3}{2p}.
$$
More recently, under the two integral conditions imposed by Wakasugi, Kita and Kusaba \cite[Theorem 2.7 and Remark 2.8]{KitaKusaba} proved blow-up in the same range of exponents as in \cite{ChenReissig} and also for $q<1+\frac{2}{p}$. Taking into account the cases $q=\frac{3}{p-1}$ and $q=1+\frac{2}{p}$ treated in \cite{Wakasugi}, we see that finite-time blow-up of solutions to \eqref{N} was already known, under the respective assumptions on the initial data, for
\begin{equation}\label{known}
q\leq\frac{3}{p-1} \quad \text{ or } \quad q\leq1+\frac{2}{p} \quad \text{ or } \quad q<\frac{5}{p}+\frac{2}{p^2}.
\end{equation}
For the blow-up of solutions to the related system obtained by replacing $|v|^p$ and $|u|^q$ in \eqref{N} with $|v_t|^p$ and $|u_t|^q$, respectively, we refer to Liu \cite{Liu}.

Concerning the global existence of solutions to \eqref{N}, Chen \cite[Theorem 2.1]{Chen26} proved that there exists a unique global mild Sobolev solution for sufficiently small initial data belonging to suitable Sobolev and Lebesgue spaces, provided that
\begin{equation}\label{chen}
p>\max\Big\{3,2+\frac{4}{q}\Big\} \quad \text{ and } \quad q>2.
\end{equation}
Here the initial data are not necessarily compactly supported.

In three space dimensions, Georgiev and Kita \cite{GK1} derived weighted pointwise estimates for solutions to the linear damped wave equation. In a subsequent paper \cite[Theorems 1.1 and 1.6]{GK2}, they determined the critical curve for Nakao's problem, which is given by
\begin{equation}\label{3d}
\frac{p+1}{pq-1}=\min\Big\{\frac{p}{2},\frac{3}{2}\Big\},\quad n=3,
\end{equation}
and proved the finite-time blow-up of solutions on this curve for suitable positive initial data.

In two space dimensions, however, comparing \eqref{known} with \eqref{chen}, we see that there is still a gap between the ranges of exponents for global existence and blow-up of solutions to \eqref{N}. Indeed, let us consider, for instance, the case $p\geq4$. Then, we obtain from \eqref{known} and \eqref{chen} the blow-up of solutions for $1<q\leq1+\frac{2}{p}$ and the global existence of small data solutions for $q>2$, respectively. Thus, neither of these results applies to the case
$$
1+\frac{2}{p}<q\leq2.
$$
For this reason, our main purpose in this paper is to determine the critical curve for \eqref{N} in two space dimensions and to prove the finite-time blow-up of solutions on this curve.

\subsection{Main results}

For $p,q>1$, we set
\begin{equation}\label{Gamma}
a_0(p)=\min\Big\{\frac{p-1}{2}, \frac{p}{4}, 1\Big\},\quad \Gamma(p,q)=p+1-(pq-2) a_0(p).
\end{equation}
Solving $\Gamma(p,q)=0$ for $q$ gives the critical curve
\begin{equation}\label{qc}
q_c(p)=\frac{2}{p}+\frac{p+1}{p a_0(p)} =\begin{cases}
\frac{4}{p-1},&1<p\leq2,\\
\frac{6}{p}+\frac{4}{p^2},&2<p\leq4,\\
1+\frac{3}{p},&p>4.
\end{cases}
\end{equation}
Since $\Gamma(p,q)=p a_0(p)(q_c(p)-q)$, we have $\Gamma(p,q)<0$ if and only if $q>q_c(p)$. We use the notions of weak and mild solutions in Definition \ref{def}.

\begin{theorem}[Global existence and nonexistence]\label{main}
Let $p,q>1$ and $u_0,u_1,v_0,v_1\in C_c^\infty(\mathbb{R}^2;\mathbb{R})$.
\begin{enumerate}[label=\textup{(\Alph*)},leftmargin=*]
\item Assume that $q>q_c(p)$ and set $b_0(p,q)=\min\{\frac{1}{2}, q a_0(p)-\frac{3}{2}\}$. For any $\delta>0$, there exist constants $\varepsilon_0,C>0$, depending only on $p,q,\delta$ and the data, such that for $0<\varepsilon\leq\varepsilon_0$ problem \eqref{N} admits a unique global continuous mild solution $(u,v)$. Moreover, $(u,v)$ is a global weak solution and satisfies
\begin{equation}\label{decay}
\begin{cases}
|u(t,x)| \leq C\varepsilon (1+t+|x|^2)^{-a_0(p)+\delta},\\
|v(t,x)| \leq C\varepsilon (1+t+|x|)^{-1/2}(1+|t-|x||)^{-b_0(p,q)+\delta}
\end{cases}
\end{equation}
for all $t\geq0$ and $x\in\mathbb{R}^2$.
\item Assume that $1<q\leq q_c(p)$, $u_0=v_0=0$, $u_1,v_1\geq0$ and $v_1\not\equiv0$. Then problem \eqref{N} admits no global weak solution for any $\varepsilon>0$.
\end{enumerate}
\end{theorem}

\begin{corollary}[Finite-time blow-up]\label{blowup}
Under the assumptions of Theorem \ref{main}\textup{(B)}, the unique maximal continuous mild solution of \eqref{N} has a finite lifespan $T_m$ for every $\varepsilon>0$, and
$$
\limsup_{t\uparrow T_m}\big(\|u(t,\cdot)\|_{L^\infty(\mathbb{R}^2)} +\|v(t,\cdot)\|_{L^\infty(\mathbb{R}^2)}\big)=\infty.
$$
\end{corollary}

\begin{remark}
For fixed initial data as in Theorem \ref{main}\textup{(B)}, we have global existence for small $\varepsilon>0$ if $q>q_c(p)$ and finite-time blow-up for every $\varepsilon>0$ if $1<q\leq q_c(p)$. In particular, blow-up occurs at $(2,4)$ and $(4,7/4)$.

On the diagonal $p=q$, the second branch of \eqref{qc} gives $p^3-6p-4=(p+2)(p^2-2p-2)=0$. Since $q_c$ is strictly decreasing and $2<1+\sqrt{3}<4$, the unique intersection occurs at $p=q=1+\sqrt{3}$. This value lies between the Fujita exponent $2$ for the damped wave equation \cite{TY,Zhang} and the Strauss exponent $(3+\sqrt{17})/2$ for the wave equation \cite{Glassey1,Glassey2,Schaeffer} in $\mathbb{R}^2$.
\end{remark}

\begin{remark}
Let $q>q_c(p)$. If $q a_0(p)\geq2$, then $b_0(p,q)=1/2$ and the weights for $v$ in \eqref{decay} agree with those for the free wave in Lemma \ref{data}, up to the loss $\delta$. If $q a_0(p)<2$, the inequality $q a_0(p)>1+(1+2a_0(p))/p$ implies $p>2$ and $-1/2<b_0(p,q)<1/2$. The exponent $b_0$ may be negative. For instance, $b_0=-1/10$ for $p=8$ and $q=7/5>q_c(8)=11/8$. Remark \ref{loss} shows that $\delta$ cannot in general be removed.
\end{remark}

\begin{figure}[!htbp]
\centering
\begin{picture}(0,0)
\put(121.335bp,61.319bp){\hyperref[known]{\phantom{\rule{11.772bp}{8.964bp}}}}
\put(315.183bp,180.953bp){\hyperlink{cite.Chen26}{\phantom{\rule{4.607bp}{5.824bp}}}}
\end{picture}%
\includegraphics{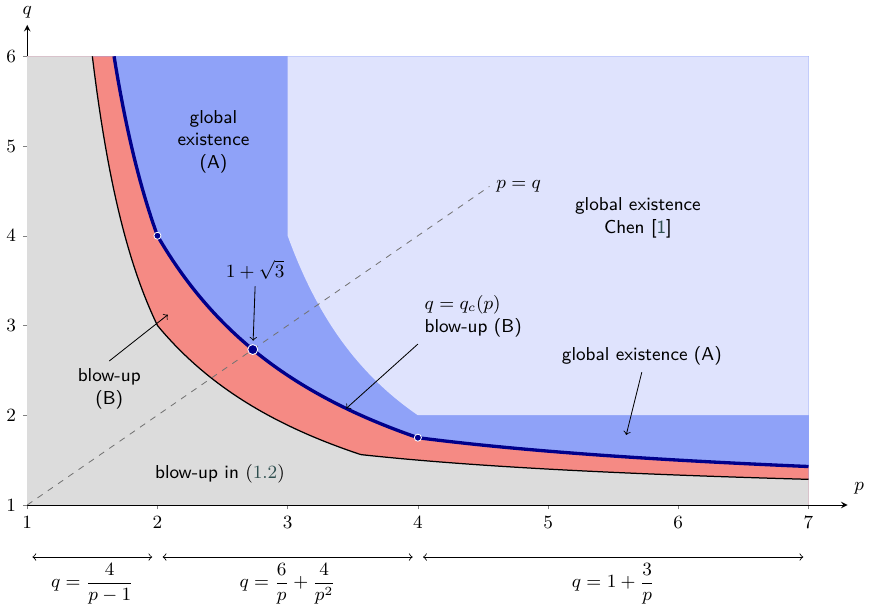}
\caption{The thick curve $q=q_c(p)$ belongs to the blow-up region. The grey and light blue regions correspond to \eqref{known} and \eqref{chen}, respectively. The points on the thin curve are included in \eqref{known} whenever $q=3/(p-1)$ or $q=1+2/p$. The red and dark blue regions give the additional ranges of blow-up and global existence, respectively.}\label{fig}
\end{figure}

Theorem \ref{main}\textup{(B)} allows $u_1\equiv0$ and imposes no support condition on the weak solution itself. To compare the ranges of $(p,q)$ in Figure \ref{fig}, we note that \eqref{qc} gives
$$
q_c(p)=\max\Big\{\frac{4}{p-1}, \frac{6}{p}+\frac{4}{p^2}, 1+\frac{3}{p}\Big\} >\max\Big\{\frac{3}{p-1}, \frac{5}{p}+\frac{2}{p^2}, 1+\frac{2}{p}\Big\}.
$$
Thus, the region in \eqref{known} lies strictly below the curve. On the other hand, \eqref{chen} implies $q>4/(p-2)\geq8/p$ for $3<p\leq4$ and $q>2$ for $p>4$. In either case, $q a_0(p)>2$, so $pq a_0(p)>2p\geq p+1+2a_0(p)$. Hence, the region given by \eqref{chen} lies above the curve.

For $p=3$, \eqref{known} gives blow-up for $1<q<17/9$, while \eqref{chen} does not apply. Since $q_c(3)=22/9$, we extend the blow-up result to $17/9\leq q\leq22/9$ and prove global existence for small data if $q>22/9$.

\subsection{The critical curve and main ideas of the proofs}\label{heur}

Let $v^0$ be the free wave with data $(0,v_1)$ as in Theorem \ref{main}\textup{(B)}. If a global weak solution exists, then $v\geq\varepsilon v^0$ almost everywhere by Corollary \ref{equiv}. For $t>16$, $|x|\leq\sqrt{t}$, $0\leq s\leq\sqrt{t}$ and $|y|\leq s$, Lemma \ref{Klow} gives $D_{t-s}(x-y)\gtrsim t^{-1}$. Hence,
$$
u(t,x)\gtrsim\frac{\varepsilon^p}{t}\int_0^{\sqrt{t}} \int_{|y|\leq s}|v^0(s,y)|^p dy ds.
$$
Put $M_0(s)=\int_{\mathbb{R}^2}|v^0(s,y)|^p dy$. As shown in the proof of Lemma \ref{first}, $\int_{|y|\leq s}|v^0(s,y)|^p dy\sim M_0(s)$ for large $s$. Integrating first in polar coordinates and then in time, we obtain
$$
M_0(s)\sim \begin{cases}
s^{2-p},&1<p<2,\\
\log s,&p=2,\\
s^{1-p/2},&p>2,
\end{cases}
\quad \text{ and } \quad
\frac{1}{t}\int_1^{\sqrt{t}}M_0(s) ds\sim \begin{cases}
t^{-a_0(p)}\log t,&p\in\{2,4\},\\
t^{-a_0(p)},&p\notin\{2,4\}.
\end{cases}
$$
The logarithm at $p=2$ comes from the radial integration in Poisson's formula and the one at $p=4$ from integrating $M_0(s)\sim s^{-1}$ in time. In particular, for large $t$ and $|x|\leq\sqrt{t}$, we have $u(t,x)\gtrsim\varepsilon^p t^{-a_0(p)}$.

Suppose now that $u(s,y)\gtrsim s^{-\alpha}$ for large $s$ and $|y|\leq\sqrt{s}$. By \eqref{uv2}, we get $v(s,y)\gtrsim s^{1-\alpha q}$ for $|y|\leq s/2$. For sufficiently large $t$ and $|x|\leq\sqrt{t}$, restricting the integral in \eqref{uM} to $\sqrt{t}/2\leq s\leq\sqrt{t}$ and $|y|\leq s/2$, we obtain
\begin{equation}\label{f}
u(t,x)\geq\frac{c}{t}\int_{\sqrt{t}/2}^{\sqrt{t}}s^{2+p-pq\alpha} ds =c' t^{-f(\alpha)},\quad f(\alpha)=\frac{pq\alpha-p-1}{2}.
\end{equation}
Since $f(a_0(p))-a_0(p)=-\Gamma(p,q)/2$, the iteration preserves the initial exponent precisely on the curve
\begin{equation}\label{2d}
\frac{p+1}{pq-2}=\min\Big\{\frac{p-1}{2}, \frac{p}{4}, 1\Big\},\quad n=2.
\end{equation}
The change of variables $s=\sqrt{t}\,z$ in \eqref{f} explains the factor $1/2$ in $f$ and hence the denominator $pq-2$ in \eqref{2d}. To compare \eqref{2d} with \eqref{3d}, recall that Kirchhoff's formula in three space dimensions involves integration over a sphere \cite{GK2}. In two space dimensions, the integral of $|v^0(s,y)|^p$ over $|y|\leq s/2$ alone is of order $s^{2-p}$ for $1<p<2$. This part of the disc in Poisson's formula gives the branch $a_0(p)=(p-1)/2$.

If $\Gamma(p,q)<0$, then $f(a_0(p))>a_0(p)$. By Lemma \ref{choice}, we can then choose $\alpha$ and $\beta$ so that both Duhamel estimates apply and yield a contraction for small $\varepsilon>0$.

If $\Gamma(p,q)>0$, we obtain a negative exponent after finitely many iterations, in contradiction with \eqref{comp} (see Section \ref{subcritical}). If $\Gamma(p,q)=0$, we have $f(a_0(p))=a_0(p)$. In this case, the logarithmic factor in Lemma \ref{oneturn} implies that $w(T)\to\infty$, where $w$ is defined in Section \ref{critical}. For large $T$, \eqref{one} gives $w(T^4)\geq w(T)^{pq}$. Since $pq\geq7>4$, iteration yields a contradiction with the polynomial upper bound obtained from \eqref{comp} with $m=w(T)$ and $\alpha=a_0(p)$.

\noindent\textbf{Notations:} We write $r=|x|$, $B_\rho=\{y\in\mathbb{R}^2:|y|\leq\rho\}$ and $Q=(0,\infty)\times\mathbb{R}^2$. The symbols $\mathbf{1}_E$ and $*$ denote the characteristic function of $E$ and spatial convolution, respectively. Positive constants $c,C$ may change from line to line and are independent of $t$ and $x$. We write $A\lesssim B$ if $A\leq CB$, and $A\sim B$ if $A\lesssim B$ and $B\lesssim A$. The space $C_c^\infty([0,\infty)\times\mathbb{R}^2)$ consists of restrictions of functions in $C_c^\infty(\mathbb{R}\times\mathbb{R}^2)$.

\noindent\textbf{This paper is organized as follows:} In Section \ref{prelim}, we derive the integral representation of weak solutions and establish local existence and uniqueness. We prove the weighted estimates in Section \ref{linear} and apply them in Section \ref{exist} to prove Theorem \ref{main}\textup{(A)}. In Section \ref{nonex}, we combine pointwise lower bounds with the test function method \cite{Wakasugi,Zhang} to prove Theorem \ref{main}\textup{(B)} and Corollary \ref{blowup}.

\section{Preliminaries}\label{prelim}

\subsection{Fundamental solutions}

For $t>0$ and $|x|<t$, we set
$$
W_t(x)=\frac{1}{2\pi\sqrt{t^2-|x|^2}},\quad D_t(x)=e^{-t/2}\cosh\Big(\frac{1}{2}\sqrt{t^2-|x|^2}\Big)W_t(x).
$$
For $|x|\geq t$, we set $W_t(x)=D_t(x)=0$. They are even and satisfy $0\leq D_t\leq W_t$. Passing to polar coordinates and setting $a=\sqrt{t^2-|x|^2}$, we obtain
\begin{equation}\label{mass}
\int_{\mathbb{R}^2}W_t(x) dx=\int_0^t da=t,\quad \int_{\mathbb{R}^2}D_t(x) dx=e^{-t/2}\int_0^t\cosh\frac{a}{2} da=1-e^{-t}\leq\min\{1,t\}.
\end{equation}
For $(K,\nu)=(W,0)$ or $(D,1)$, we write
$$
\mathcal{L}=\partial_t^2-\Delta+\nu\partial_t,\quad \mathcal{L}^*=\partial_t^2-\Delta-\nu\partial_t.
$$
Making the change of variables $y=tz$ and setting $b=\sqrt{1-|z|^2}$, we get
\begin{equation}\label{scaled}
(K_t*g)(x)=\int_{|z|<1}k(t,z) g(x-tz) dz,\quad k(t,z)=\begin{cases}
\frac{t}{2\pi b},&K=W,\\
\frac{t e^{-t/2}\cosh(tb/2)}{2\pi b},&K=D.
\end{cases}
\end{equation}
For $0\leq t\leq T$ and $j\geq0$, we have $|\partial_t^jk(t,z)|\leq C_{j,T}/b$. Since $1/b$ is integrable on $B_1$, \eqref{scaled} defines a smooth function up to $t=0$ for $g\in C_c^\infty(\mathbb{R}^2)$. If $\operatorname{supp} g\subset B_R$, then $(K_t*g)(x)=\partial_t(K_t*g)(x)=0$ for $|x|>t+R$. Moreover,
\begin{equation}\label{dK}
|\partial_t(K_t*g)|\leq\Big(1+\frac{1}{t}\Big)K_t*|g|+K_t*|\nabla g|\quad(t>0).
\end{equation}
Indeed, $\partial_t k=k/t$ for $K=W$, while $\partial_t k=k(1/t-1/2+(b/2)\tanh(tb/2))$ for $K=D$. Differentiating \eqref{scaled} and using $|z|<1$ and $0\leq b\tanh(tb/2)\leq1$, we obtain \eqref{dK}.

\begin{lemma}\label{lin}
Let $g\in C_c^\infty(\mathbb{R}^2)$. Then $w(t)=K_t*g$ satisfies $\mathcal{L} w=0$ on $[0,\infty)\times\mathbb{R}^2$ with $w(0)=0$ and $w_t(0)=g$.
\end{lemma}
\begin{proof}
We use the method of descent with $\lambda=\nu/2$. By Kirchhoff's formula \cite[Section 2.4]{Evans}, the solution of $Z_{tt}-\Delta_{x,\xi}Z=0$ in $\mathbb{R}^3$ with data $(0,e^{\lambda\xi}g(x))$, $(x,\xi)\in\mathbb{R}^2\times\mathbb{R}$, is given by
$$
Z(t,x,\xi)=\frac{1}{4\pi t}\int_{|(y,\eta)|=t}e^{\lambda(\xi-\eta)}g(x-y) dS(y,\eta).
$$
On the hemispheres $\eta=\pm\sqrt{t^2-|y|^2}$, we have $ dS=t(t^2-|y|^2)^{-1/2} dy$. Adding the two integrals, we obtain $Z=e^{\lambda\xi}z(t,x)$, where
$$
z(t,x)=\int_{|y|<t}\frac{\cosh(\lambda\sqrt{t^2-|y|^2})}{2\pi\sqrt{t^2-|y|^2}} g(x-y) dy.
$$
It follows that $z_{tt}-\Delta z=\lambda^2z$, $z(0)=0$ and $z_t(0)=g$. Since $w=K_t*g=e^{-\lambda t}z$, we deduce that
$$
\mathcal{L} w=e^{-\lambda t}(z_{tt}-\Delta z-\lambda^2z)=0,\quad w(0)=0,\quad w_t(0)=g.
$$
\end{proof}

For a function $F$ on $[0,T)\times\mathbb{R}^2$, we denote the Duhamel integral by
$$
I_K[F](t,x)=\int_0^t(K_{t-s}*F(s))(x) ds.
$$

\begin{lemma}\label{duh}
Let $0<T\leq\infty$ and $F\in C([0,T)\times\mathbb{R}^2)$. Then $I_K[F]\in C([0,T)\times\mathbb{R}^2)$. If $F(s,y)=0$ for $|y|>s+R$, then $I_K[F](t,x)=0$ for $|x|>t+R$.
\end{lemma}
\begin{proof}
We set $F(s,y)=0$ for $s<0$. Using \eqref{scaled} and the change of variables $\tau=t-s$, we obtain
$$
I_K[F](t,x)=\int_0^\infty\mathbf{1}_{\tau<t}\int_{|z|<1} k(\tau,z)F(t-\tau,x-\tau z) dz d\tau.
$$
Let $(t_n,x_n)\to(t,x)$ and choose $T'<T$ such that $t_n\leq T'$ for all $n$. For $0\leq\tau<t_n$ and $|z|<1$, the points $(t_n-\tau,x_n-\tau z)$ lie in a fixed compact set. By continuity of $F$, the integrands converge for $\tau\ne t$. Since they are bounded by $C\mathbf{1}_{\tau\leq T'}/b$, we obtain the continuity of $I_K[F]$ by dominated convergence. The support property follows from $|x-y|<t-s$ and $|y|\leq s+R$, which imply $|x|<t+R$.
\end{proof}

\subsection{Weak and mild solutions}

\begin{definition}\label{def}
A pair of real-valued functions $u\in L^q_{\mathrm{loc}}([0,\infty)\times\mathbb{R}^2)$ and $v\in L^p_{\mathrm{loc}}([0,\infty)\times\mathbb{R}^2)$ is a \emph{global weak solution} of \eqref{N} if, for every $\varphi\in C_c^\infty([0,\infty)\times\mathbb{R}^2)$, we have
\begin{align}
\iint_Q u(\varphi_{tt}-\Delta\varphi-\varphi_t) dx dt =&\iint_Q|v|^p\varphi dx dt+\varepsilon\int_{\mathbb{R}^2}\big[(u_0+u_1)\varphi(0,x)-u_0\varphi_t(0,x)\big] dx,\label{W1}\\
\iint_Q v(\varphi_{tt}-\Delta\varphi) dx dt =&\iint_Q|u|^q\varphi dx dt+\varepsilon\int_{\mathbb{R}^2}\big[v_1\varphi(0,x)-v_0\varphi_t(0,x)\big] dx.\label{W2}
\end{align}
For $0<T\leq\infty$, a pair $u,v\in C([0,T)\times\mathbb{R}^2)$ is a \emph{mild solution} of \eqref{N} on $[0,T)$ if
\begin{equation}\label{M}
u=\varepsilon u^0+I_D[|v|^p],\quad v=\varepsilon v^0+I_W[|u|^q] \quad \text{ on } [0,T)\times\mathbb{R}^2,
\end{equation}
where
\begin{equation}\label{free}
u^0(t)=D_t*(u_0+u_1)+\partial_t(D_t*u_0),\quad v^0(t)=W_t*v_1+\partial_t(W_t*v_0).
\end{equation}
The mild solution is global if $T=\infty$.
\end{definition}

To show that \eqref{M} holds almost everywhere for every global weak solution, we first prove an identity for $\mathcal{L}^*$.

\begin{lemma}\label{dual}
For $\varphi\in C_c^\infty([0,\infty)\times\mathbb{R}^2)$, $s\geq0$ and $y\in\mathbb{R}^2$, we have
$$
\int_0^\infty\big(K_\tau*(\mathcal{L}^*\varphi)(s+\tau)\big)(y) d\tau=\varphi(s,y).
$$
\end{lemma}
\begin{proof}
For fixed $s\geq0$, let $\psi(\tau,x)=\varphi(s+\tau,x)$ and $w(\tau)=K_\tau*g$ with $g\in C_c^\infty(\mathbb{R}^2)$. Integrating by parts and applying Lemma \ref{lin}, we obtain
$$
\iint_Q w \mathcal{L}^*\psi dx d\tau=\iint_Q(\mathcal{L} w)\psi dx d\tau+\int_{\mathbb{R}^2}g(x)\psi(0,x) dx=\int_{\mathbb{R}^2}g(x)\varphi(s,x) dx.
$$
By Fubini's theorem and the evenness of $K_\tau$, the left-hand side equals
$$
\int_{\mathbb{R}^2}g(y)\int_0^\infty\big(K_\tau*(\mathcal{L}^*\varphi)(s+\tau)\big)(y) d\tau dy.
$$
Since $g$ is arbitrary and the inner integral is continuous in $y$ by \eqref{scaled}, we deduce the identity for every $y\in\mathbb{R}^2$.
\end{proof}

\begin{lemma}\label{rep}
Let $w,F\in L^1_{\mathrm{loc}}([0,\infty)\times\mathbb{R}^2)$ and $g,h\in C_c^\infty(\mathbb{R}^2)$. Then $I_K[F]$ converges absolutely almost everywhere and belongs to $L^1_{\mathrm{loc}}([0,\infty)\times\mathbb{R}^2)$. Moreover, the following assertions are equivalent.
\begin{enumerate}[label=\textup{(\roman*)}]
\item For every $\varphi\in C_c^\infty([0,\infty)\times\mathbb{R}^2)$, we have
$$
\iint_Q w \mathcal{L}^*\varphi dx dt=\iint_Q F\varphi dx dt+\int_{\mathbb{R}^2}\big[g(x)\varphi(0,x)-h(x)\varphi_t(0,x)\big] dx.
$$
\item $w(t)=K_t*g+\partial_t(K_t*h)+I_K[F](t)$ almost everywhere in $Q$.
\end{enumerate}
\end{lemma}
\begin{proof}
For $T,\rho>0$, set $Q_{T,\rho}=(0,T)\times B_\rho$. If $(t,x)\in Q_{T,\rho}$ and $|x-y|<t-s$ with $0<s<t$, then $|y|\leq\rho+T$. By Tonelli's theorem and \eqref{mass}, we have
$$
\iint_{Q_{T,\rho}} I_K[|F|] dx dt\leq\int_0^T \int_{B_{\rho+T}} |F(s,y)|\int_s^T(t-s) dt dy ds\leq\frac{T^2}{2}\|F\|_{L^1(Q_{T,\rho+T})}.
$$
This gives the absolute convergence of $I_K[F]$ almost everywhere and its local integrability. It also justifies the use of Fubini's theorem below.

To prove \textup{(ii)}$\Rightarrow$\textup{(i)}, we use the evenness of $K_\tau$ and Lemma \ref{dual} to obtain
$$
\iint_Q I_K[F] \mathcal{L}^*\varphi dx dt =\iint_Q F(s,y)\int_0^\infty\big(K_\tau*(\mathcal{L}^*\varphi)(s+\tau)\big)(y) d\tau dy ds=\iint_Q F(s,y)\varphi(s,y) dy ds.
$$
Similarly, taking $s=0$ in Lemma \ref{dual} and integrating by parts in $t$ for the term involving $h$, we get
\begin{align*}
\iint_Q(K_t*g) \mathcal{L}^*\varphi dx dt =&\int_{\mathbb{R}^2}g(y)\varphi(0,y) dy,\\
\iint_Q\partial_t(K_t*h) \mathcal{L}^*\varphi dx dt =&-\iint_Q(K_t*h) \mathcal{L}^*\varphi_t dx dt=-\int_{\mathbb{R}^2}h(y)\varphi_t(0,y) dy.
\end{align*}
Since $(K_t*h)|_{t=0}=0$, there is no contribution from the lower limit of integration. Adding these three identities and using \textup{(ii)}, we obtain \textup{(i)}.

Conversely, assume \textup{(i)} and denote the right-hand side of \textup{(ii)} by $\bar{w}$. By the preceding argument, $\iint_Q(w-\bar{w})\mathcal{L}^*\varphi dx dt=0$ for every test function $\varphi$. Given $\psi\in C_c^\infty(Q)$ supported in $Q_{T,\rho}$, we set
$$
\varphi(s,y)=\int_0^\infty\big(K_\tau*\psi(s+\tau)\big)(y) d\tau.
$$
By \eqref{scaled}, we may differentiate under the integral sign in $s$ and $y$. For $s\geq0$, $\varphi$ is supported in $[0,T]\times B_{\rho+T}$. For $s<0$, we set $\psi(s,y)=0$ and define $\varphi(s,y)$ by the same formula. Multiplying the extension of $\varphi$ by a smooth cut-off equal to $1$ for $s\geq0$ and $0$ for $s\leq-1$, we obtain an admissible test function. By Lemma \ref{dual}, we have
$$
\mathcal{L}^*\varphi(s,y)=\int_0^\infty\big(K_\tau*(\mathcal{L}^*\psi)(s+\tau)\big)(y) d\tau=\psi(s,y)\quad(s\geq0).
$$
Since $\iint_Q(w-\bar{w})\psi dy ds=0$ for every $\psi\in C_c^\infty(Q)$, we conclude that $w=\bar{w}$ almost everywhere in $Q$.
\end{proof}

Applying Lemma \ref{rep} to \eqref{W1} with $K=D$ and to \eqref{W2} with $K=W$, we obtain the following corollary.

\begin{corollary}\label{equiv}
Let $u\in L^q_{\mathrm{loc}}([0,\infty)\times\mathbb{R}^2)$ and $v\in L^p_{\mathrm{loc}}([0,\infty)\times\mathbb{R}^2)$. The pair $(u,v)$ is a global weak solution of \eqref{N} if and only if \eqref{M} holds almost everywhere in $(0,\infty)\times\mathbb{R}^2$. In particular, every global mild solution is a global weak solution.
\end{corollary}

\subsection{Local existence, uniqueness and continuation}

\begin{lemma}\label{uniq}
For fixed data and $\varepsilon>0$, problem \eqref{N} admits at most one mild solution on $[0,T)$, $0<T\leq\infty$. If the data are supported in $B_R$, then $u(t,x)=v(t,x)=0$ for $|x|>t+R$.
\end{lemma}
\begin{proof}
Let $(u,v)$ and $(\bar{u},\bar{v})$ be two mild solutions with the same data. For $0<T_0<T$ and $x_0\in\mathbb{R}^2$, consider the backward cone $\mathcal{K}=\{(t,x):0\leq t\leq T_0, |x-x_0|\leq T_0-t\}$. Since the solutions are bounded on $\mathcal{K}$ and $p,q>1$, both nonlinearities have a common Lipschitz constant $L$ on their range. We set
$$
h(t)=\max_{|x-x_0|\leq T_0-t}\big(|u-\bar{u}|+|v-\bar{v}|\big)(t,x),\quad 0\leq t\leq T_0.
$$
The function $h$ is continuous by the substitution $x=x_0+(T_0-t)z$, $|z|\leq1$. If $(t,x)\in\mathcal{K}$, $0\leq s<t$ and $|x-y|<t-s$, then $(s,y)\in\mathcal{K}$. Subtracting the corresponding equations in \eqref{M} and using \eqref{mass}, we get
$$
h(t)\leq 2L\int_0^t(t-s)h(s) ds\leq2T_0L\int_0^th(s) ds.
$$
By Gronwall's inequality, $h=0$. Thus, the solutions agree at every vertex $(T_0,x_0)$.

If $|x_0|>T_0+R$, then $|x|\geq|x_0|-T_0+t>t+R$ on $\mathcal{K}$. It follows from \eqref{free} that $u^0(t,x)=v^0(t,x)=0$ on $\mathcal{K}$. Applying the same argument with $(\bar{u},\bar{v})=(0,0)$ on $\mathcal{K}$, we deduce that $u(T_0,x_0)=v(T_0,x_0)=0$.
\end{proof}

\begin{lemma}\label{local}
For $u_0,u_1,v_0,v_1\in C_c^\infty(\mathbb{R}^2)$ and $\varepsilon>0$, problem \eqref{N} admits a unique maximal mild solution on $[0,T_m)$, where $0<T_m\leq\infty$. If $T_m<\infty$, then $|u|+|v|$ is unbounded on $[0,T_m)\times\mathbb{R}^2$.
\end{lemma}
\begin{proof}
Let the data be supported in $B_R$ and $0\leq t_0\leq T_1<\infty$. For $t_0>0$, assume that \eqref{M} holds on $[0,t_0]$ with $|u|,|v|\leq M$. For $t_0\leq t\leq t_0+1$, we set
$$
A(t)=\varepsilon u^0(t)+\int_0^{t_0}D_{t-s}*|v(s)|^p ds,\quad B(t)=\varepsilon v^0(t)+\int_0^{t_0}W_{t-s}*|u(s)|^q ds.
$$
By Lemma \ref{uniq} and the proof of Lemma \ref{duh}, $A$ and $B$ are continuous and satisfy $A(t,x)=B(t,x)=0$ for $|x|>t+R$. Moreover, it follows from \eqref{mass} that
$$
\max\{|A(t,x)|,|B(t,x)|\}\leq M' \quad \text{ for } t_0\leq t\leq t_0+1,
$$
where $M'>0$ depends only on $M,T_1,\varepsilon,p,q$ and the initial data.

For $0<\theta\leq1$, we define the Banach space
$$
X_\theta:=\big\{(u,v)\in C([t_0,t_0+\theta]\times\mathbb{R}^2)^2:u(t,x)=v(t,x)=0 \text{ for } |x|>t+R\big\}
$$
equipped with the norm
$$
\|(u,v)\|_{X_\theta}:=\max\{\|u\|_\infty,\|v\|_\infty\}.
$$
For $U=(u,v)\in X_\theta$, we define the mapping $\Phi$ by
$$
\Phi(U)(t):=\left(A(t)+\int_{t_0}^t D_{t-s}*|v(s)|^p ds,\quad B(t)+\int_{t_0}^t W_{t-s}*|u(s)|^q ds\right).
$$
By Lemma \ref{duh}, we have $\Phi(X_\theta)\subset X_\theta$. Let $U,\bar{U}\in X_\theta$ satisfy $\|U\|_{X_\theta},\|\bar{U}\|_{X_\theta}\leq2M'$. Using \eqref{mass} and the mean value theorem together with
$$
\int_{t_0}^t(t-s) ds=\frac{(t-t_0)^2}{2}\leq\frac{\theta^2}{2},
$$
we obtain
$$
\|\Phi(U)-\Phi(\bar{U})\|_{X_\theta}\leq\frac{\theta^2}{2}\max\big\{p(2M')^{p-1},q(2M')^{q-1}\big\}\|U-\bar{U}\|_{X_\theta}.
$$
Choosing $\theta$ sufficiently small, independently of $t_0$, such that
$$
\theta^2\max\big\{p(2M')^{p-1},q(2M')^{q-1}\big\}\leq1,
$$
we deduce that
\begin{align*}
\|\Phi(U)-\Phi(\bar{U})\|_{X_\theta}&\leq\frac{1}{2}\|U-\bar{U}\|_{X_\theta},\\
\|\Phi(U)\|_{X_\theta}&\leq\|\Phi(0)\|_{X_\theta}+\frac{1}{2}\|U\|_{X_\theta}\leq M'+M'=2M'.
\end{align*}
Hence, by Banach's fixed point theorem, $\Phi$ admits a unique fixed point in the closed ball of radius $2M'$ in $X_\theta$. For $t_0=0$, we obtain the local existence of a mild solution. For $t_0>0$, the fixed point coincides with the given solution at $t=t_0$ and thus extends it to $[0,t_0+\theta]$.

By Lemma \ref{uniq}, we obtain a unique maximal mild solution on $[0,T_m)$. Assume that $T_m<\infty$ and $|u|,|v|\leq M$ on $[0,T_m)\times\mathbb{R}^2$. Taking $T_1=T_m$ and recalling that $\theta$ is independent of $t_0$, we may choose $0<t_0<T_m$ such that $t_0+\theta>T_m$. This contradicts the maximality of $T_m$.
\end{proof}

\section{Weighted pointwise estimates for the linear problems}\label{linear}

To prove Theorem \ref{main}\textup{(A)}, we estimate $I_D[|v|^p]$ using the weights for $v$ in \eqref{decay} and $I_W[|u|^q]$ using the weight for $u$.

\subsection{The damped wave equation}

\begin{lemma}\label{Dup}
For all $\tau>0$ and $z\in\mathbb{R}^2$, we have
$$
D_\tau(z)\leq\mathbf{1}_{\tau\geq1} \tau^{-1}e^{-|z|^2/(4\tau)}+2e^{-\tau/4}W_\tau(z).
$$
\end{lemma}
\begin{proof}
Since $D_\tau(z)=W_\tau(z)=0$ for $|z|\geq\tau$ and $D_\tau\leq W_\tau\leq2e^{-\tau/4}W_\tau$ for $0<\tau<1$, it suffices to consider $|z|<\tau$ and $\tau\geq1$. Setting $\sigma=\sqrt{\tau^2-|z|^2}$, we have
$$
D_\tau(z)\leq e^{(\sigma-\tau)/2}W_\tau(z),\quad \sigma-\tau=-\frac{|z|^2}{\sigma+\tau}\leq-\frac{|z|^2}{2\tau}.
$$
For $\sigma\geq\tau/2$, we obtain $D_\tau(z)\leq(\pi\tau)^{-1}e^{-|z|^2/(4\tau)}$ since $W_\tau(z)=(2\pi\sigma)^{-1}$. For $\sigma<\tau/2$, the first inequality gives $D_\tau(z)\leq e^{-\tau/4}W_\tau(z)$.
\end{proof}

\begin{proposition}\label{damped}
Let $\mu>0$, $\gamma\in\mathbb{R}$, $\mu+\gamma>1$, $R\geq0$ and $0<\alpha<\min\{1,\frac{\mu}{2},\frac{\mu+\gamma-1}{2}\}$. Assume that $F\in C([0,\infty)\times\mathbb{R}^2)$ satisfies $F(t,x)=0$ for $|x|>t+R$ and
$$
|F(t,x)|\leq(1+t+|x|)^{-\mu}(1+|t-|x||)^{-\gamma}.
$$
Then $|I_D[F](t,x)|\leq C(1+t+|x|^2)^{-\alpha}$ for all $t\geq0$ and $x\in\mathbb{R}^2$, where $C=C(\mu,\gamma,\alpha,R)>0$.
\end{proposition}
\begin{proof}
Let $\lambda=2\alpha$ and $\rho=(1+t+|x|^2)^{1/2}$. By assumption, $0<\lambda<\min\{2,\mu,\mu+\gamma-1\}$. Since $D_t\geq0$, it suffices to show $I_D[|F|](t,x)\leq C\rho^{-\lambda}$. By Lemma \ref{duh}, we may assume $t>0$ and $|x|\leq t+R$. Therefore,
\begin{equation}\label{rho}
\rho^2\leq(1+t)+(t+R)^2\leq2(1+R)^2(1+t)^2, \quad \text{ hence } (1+t)^{-\lambda}\leq C\rho^{-\lambda}.
\end{equation}

To estimate $|F(s,y)|$ by a function which is integrable in $s$, we set $g=\max\{0,\lambda+1-\mu\}\in[0,1)$ and
$$
G(s,y)=(1+s+|y|)^{-(\lambda+1-g)}(1+|s-|y||)^{-g}.
$$
If $\gamma\geq0$, then $g\leq\gamma$ and $\lambda+1-g\leq\mu$, so $|F|\leq G$. If $\gamma<0$, then $\mu+\gamma>\lambda+1$ and $g=0$. Using $1+|s-|y||\leq1+s+|y|$, we get $|F(s,y)|\leq(1+s+|y|)^{-(\mu+\gamma)}\leq G(s,y)$.

Applying Lemma \ref{Dup} and splitting the Gaussian integral at $s=t/2$, we obtain $I_D[|F|](t,x)\leq2J_W+J_1+J_2$, where
\begin{align*}
J_W =&\int_0^t e^{-(t-s)/4} \int_{\mathbb{R}^2}W_{t-s}(x-y)G(s,y) dy ds,\\
J_i =&\int_{S_i} \int_{\mathbb{R}^2}\frac{e^{-|x-y|^2/(4(t-s))}}{t-s} G(s,y) dy ds\quad(i=1,2),
\end{align*}
with $S_1=[0,t/2]\cap[0,t-1]$ and $S_2=[t/2,t-1]$.

\emph{Estimate of $J_W$.} For $\tau=t-s$ and $|x-y|<\tau$, we have $1+t+|x|\leq(1+s+|y|)(1+2\tau)$. Since $0\leq g<1$, it follows from \eqref{mass} that
$$
J_W\leq(1+t+|x|)^{-(\lambda+1-g)}\int_0^\infty e^{-\tau/4}\tau(1+2\tau)^{\lambda+1} d\tau\leq C(1+t+|x|)^{-\lambda}\leq C\rho^{-\lambda},
$$
where we used $\rho\leq1+\sqrt{t}+|x|\leq2(1+t+|x|)$.

\emph{Estimate of $J_1$.} Since $S_1$ is empty for $t<1$, we may assume that $t\geq1$. For $s\in S_1$, the Gaussian kernel is bounded by $2t^{-1}e^{-|x-y|^2/(4t)}$. Setting $\varrho=|y|$ and using $s-\varrho\geq(s+\varrho)/3$ for $s>2\varrho$, we derive
$$
\int_0^\infty G(s,y) ds \leq 2(1+\varrho)^{-(\lambda+1-g)}\int_0^\varrho(1+\sigma)^{-g} d\sigma+3^g\int_{2\varrho}^\infty(1+s+\varrho)^{-\lambda-1} ds \leq C(1+\varrho)^{-\lambda},
$$
since $g<1$ and $\lambda>0$. Consequently,
$$
J_1\leq\frac{C}{t}\int_{\mathbb{R}^2}e^{-|x-y|^2/(4t)}(1+|y|)^{-\lambda} dy.
$$
If $r\leq\sqrt{t}$, we split the integral at $|y|=\sqrt{t}$. Taking into account $\lambda<2$ and $\rho^2\leq3t$, we get
$$
J_1\leq\frac{C}{t}\int_{|y|\leq\sqrt{t}}|y|^{-\lambda} dy+Ct^{-\lambda/2}\int_{\mathbb{R}^2}\frac{e^{-|x-y|^2/(4t)}}{t} dy\leq Ct^{-\lambda/2}\leq C\rho^{-\lambda}.
$$
If $r>\sqrt{t}$, then $|x-y|\geq r/2$ for $|y|\leq r/2$. Splitting at $|y|=r/2$ and using $\rho^2\leq3r^2$, we obtain
$$
J_1\leq\frac{C}{t} e^{-r^2/(16t)}r^{2-\lambda}+Cr^{-\lambda}\leq Cr^{-\lambda}\leq C\rho^{-\lambda}.
$$

\emph{Estimate of $J_2$.} For $s\in S_2$, we have $t\geq2$ and
$$
G(s,y)\leq C(1+t)^{-(\lambda+1-g)}(1+|s-|y||)^{-g}.
$$
We cover $S_2$ by the intervals $T\leq t-s\leq2T$, $T=2^j\leq t/2$, $j\geq0$. On each interval, the Gaussian kernel is bounded by $T^{-1}e^{-|x-y|^2/(8T)}$. Moreover,
$$
\int_{t-2T}^{t-T}(1+|s-|y||)^{-g} ds\leq2\int_0^{T/2}(1+\sigma)^{-g} d\sigma\leq CT^{1-g}.
$$
Integrating first in $s$ and then in $y$, we deduce that
$$
J_2\leq C(1+t)^{-(\lambda+1-g)}\sum_{\substack{j\geq0, 2^j\leq t/2}}2^{j(1-g)}\leq C(1+t)^{-\lambda}\leq C\rho^{-\lambda},
$$
where we used $g<1$ and \eqref{rho}. Combining the estimates for $J_W$, $J_1$ and $J_2$ completes the proof.
\end{proof}

\subsection{The wave equation}

\begin{proposition}\label{wave}
Let $\kappa>1$, $\beta\in\mathbb{R}$ and $R\geq0$. Assume that one of the following conditions holds.
\begin{enumerate}[label=\textup{(\roman*)}]
\item $\kappa>2$ and $\beta=\frac{1}{2}$.
\item $1<\kappa<2$ and $\beta<\kappa-\frac{3}{2}$.
\end{enumerate}
Let $F\in C([0,\infty)\times\mathbb{R}^2)$ satisfy $F(t,x)=0$ for $|x|>t+R$ and $|F(t,x)|\leq(1+t+|x|^2)^{-\kappa}$. Then there exists a constant $C=C(\kappa,\beta,R)>0$ such that
$$
|I_W[F](t,x)|\leq C(1+t+|x|)^{-1/2}(1+|t-|x||)^{-\beta}\quad(t\geq0, x\in\mathbb{R}^2).
$$
\end{proposition}

We use the support condition on $F$ only in the proof of \textup{(ii)}, where $\beta$ may be negative. To prove \textup{(i)}, we first estimate the integral of $W_\tau$ over a disc.

\begin{lemma}\label{disc}
There exists a constant $C>0$ such that
$$
(W_\tau*\mathbf{1}_{B_\ell})(x)\leq C \ell^2(\tau+r)^{-1/2}(\ell+|\tau-r|)^{-1/2} \quad \text{ for all } \tau,\ell>0 \text{ and } x\in\mathbb{R}^2.
$$
Moreover, $(W_\tau*\mathbf{1}_{B_\ell})(x)=0$ for $r\geq\tau+\ell$.
\end{lemma}
\begin{proof}
Let $A=\int_{\{|z|<\tau, |z-x|\leq\ell\}}W_\tau(z) dz$. Since the integration domain is empty for $r\geq\tau+\ell$, we assume $r<\tau+\ell$.

If $\tau<\ell$, then $\tau+r<3\ell$ and $\ell+|\tau-r|<3\ell$. Thus, the required bound follows from $A\leq\tau<\ell$ by \eqref{mass}.

Let $\tau\geq\ell$ and $r<\tau-2\ell$. For $|z-x|\leq\ell$, we have $\tau-|z|\geq(\tau-r)/2$ and $\tau+|z|\geq(\tau+r)/2$. Integrating over the disc and using $\ell+|\tau-r|\leq3(\tau-r)/2$, we get
$$
A\leq\frac{\ell^2}{\sqrt{(\tau-r)(\tau+r)}}\leq C\ell^2(\tau+r)^{-1/2}(\ell+|\tau-r|)^{-1/2}.
$$

It remains to consider $\tau\geq\ell$ and $\tau-2\ell\leq r<\tau+\ell$. Here $|z|\geq\tau-3\ell$ and $W_\tau(z)\leq(2\pi)^{-1}\tau^{-1/2}(\tau-|z|)^{-1/2}$. We claim that the arc $\{|z|=\varrho, |z-x|\leq\ell\}$ has length at most $2\pi\ell$. For $\varrho\leq\ell$, the whole circle has length $2\pi\varrho\leq2\pi\ell$. For $\varrho>\ell$ and a nonempty arc, let $\vartheta\in[-\pi,\pi]$ be the angle between $x$ and $z$. Since $\varrho^2+r^2-2r\varrho\cos\vartheta\leq\ell^2<\varrho^2$ and $\varrho|\sin\vartheta|\leq\ell$, we obtain $\cos\vartheta>0$ and $|\vartheta|\leq\pi\ell/(2\varrho)$. Hence the arc has length at most $\pi\ell$. Passing to polar coordinates and setting $\sigma=\tau-|z|$, we derive
$$
A\leq\frac{1}{2\pi}\tau^{-1/2}\cdot2\pi\ell\int_0^{3\ell}\sigma^{-1/2} d\sigma=2\sqrt{3} \tau^{-1/2}\ell^{3/2}.
$$
Since $\tau+r\leq3\tau$ and $\ell+|\tau-r|\leq3\ell$, this proves the assertion.
\end{proof}

\begin{proof}[Proof of Proposition \ref{wave}, case \textup{(i)}]
By \eqref{mass}, $|I_W[F](t,x)|\leq t^2/2$, which suffices for $t+r\leq1$. For $t+r\geq1$ and $t>0$, we put $\varrho=(1+s)^{1/2}$ and use the estimate
$$
(1+s+|y|^2)^{-\kappa}\leq4^\kappa\sum_{j\geq0}2^{-2\kappa j}\varrho^{-2\kappa}\mathbf{1}_{\{|y|\leq2^j\varrho\}},
$$
which follows by taking the least $j\geq0$ with $|y|\leq2^j\varrho$. Applying Lemma \ref{disc} with $\tau=t-s$ and $\ell=2^j\varrho$, we bound the contribution of the $j$-th term to $(W_{t-s}*|F(s)|)(x)$ by
$$
C2^{(2-2\kappa)j}\varrho^{2-2\kappa}(t-s+r)^{-1/2}(\varrho+|t-s-r|)^{-1/2}.
$$
Summing over $j$ and putting $\omega=t-r$, we obtain $|I_W[F](t,x)|\leq CI$, where
$$
I=\int_0^t(1+s)^{1-\kappa}(t-s+r)^{-1/2}\big((1+s)^{1/2}+|\omega-s|\big)^{-1/2} ds.
$$
We show that $I\leq C(t+r)^{-1/2}(1+|\omega|)^{-1/2}$. If $\omega\leq0$, or if $\omega>0$ and $s\leq\omega/2$, then
$$
t-s+r\geq(t+r)/2,\quad (1+s)^{1/2}+|\omega-s|\geq(1+|\omega|)/2.
$$
Since $\int_0^\infty(1+s)^{1-\kappa} ds=1/(\kappa-2)$, the estimate for $I$ follows when $\omega\leq0$. For $\omega>0$, the same argument gives the required bound on $[0,\omega/2]$.

Let $\omega>0$ and $\omega/2\leq s\leq t$. If $r\geq t/2$, then $t-s+r\geq(t+r)/3$, and it suffices to prove
$$
\int_{\omega/2}^\infty(1+s)^{1-\kappa}\big((1+s)^{1/2}+|\omega-s|\big)^{-1/2} ds\leq C(1+\omega)^{-1/2}.
$$
For $0<\omega\leq1$, we use the integrability of $(1+s)^{1-\kappa}$. For $\omega\geq1$, splitting at $s=2\omega$ and using $|\omega-s|\geq s/2$ on the second interval, we estimate the left-hand side by
$$
C\omega^{1-\kappa}\int_{|s-\omega|\leq\omega}|\omega-s|^{-1/2} ds+C\int_{2\omega}^\infty s^{1/2-\kappa} ds\leq C\omega^{3/2-\kappa}\leq C\omega^{-1/2}.
$$

If $r<t/2$, then $s\geq\omega/2>t/4$. For $\tau=t-s$, we have $t-s+r\geq\tau$ and $|\omega-s|=|\tau-r|$. Applying the arithmetic-geometric mean inequality for $\tau\geq1$, we bound the remaining integral by
\begin{align*}
C(1+t)^{1-\kappa}\int_0^t\frac{ d\tau}{\tau^{1/2}(1+|\tau-r|)^{1/2}} \leq& C(1+t)^{1-\kappa}\Big(2+\frac{1}{2}\int_1^{\max\{t,1\}}\Big[\frac{1}{\tau}+\frac{1}{1+|\tau-r|}\Big] d\tau\Big)\\
\leq& C(1+t)^{1-\kappa}\log(2+t).
\end{align*}
Since $\kappa>2$, we conclude that $(1+t)^{1-\kappa}\log(2+t)\leq C(1+t)^{-1}\leq C(t+r)^{-1/2}(1+\omega)^{-1/2}$.
\end{proof}

\begin{proof}[Proof of Proposition \ref{wave}, case \textup{(ii)}]
For fixed $(t,x)$, we write
$$
\varrho=|y|,\quad z=x-y,\quad\tau=t-s,\quad\omega=t-r,\quad\Omega=\max\{\omega,1\}.
$$
By the support condition on $F$ and the positivity of $W_\tau$, we have
$$
|I_W[F](t,x)|\leq I:=\int_0^t \int_{\mathbb{R}^2}W_{t-s}(x-y)f(s,y) dy ds,\quad f(s,y)=(1+s+|y|^2)^{-\kappa}\mathbf{1}_{\{|y|\leq s+R\}}.
$$
We use Tonelli's theorem to change the order of integration. For $a>0$ and $b\geq0$, integration in polar coordinates gives
\begin{equation}\label{par}
\int_{|y|^2\geq b}(a+|y|^2)^{-\kappa} dy=\frac{\pi}{\kappa-1}(a+b)^{1-\kappa}.
\end{equation}

If $r\geq t+R$, the conditions $|x-y|<t-s$ and $|y|\leq s+R$ are incompatible, so $I=0$. For $r<t+R$ and $t\leq4+2R$, the bound $I\leq t^2/2$ suffices since both weights are bounded below by positive constants. We may therefore assume $t\geq4+2R$ and $r<t+R$, so that
\begin{equation}\label{uR}
0<\omega+R\leq(1+R)\Omega,\quad t+R+r\leq2t+2R\leq3t.
\end{equation}

\emph{Case 1. $r\leq t/2$.} Since $1+t+r\sim1+|t-r|\sim t$ and $\beta<\kappa-3/2$, it suffices to show $I\leq Ct^{1-\kappa}\log t$.

For $s\leq t/4$ and $\varrho\leq t/8$, we have $|z|\leq5t/8$ and $\tau\geq3t/4$, whence $W_\tau(z)\leq C/t$. For $\varrho>t/8$, we use $f(s,y)\leq Ct^{-2\kappa}$. Applying \eqref{par} and \eqref{mass} to these two regions, respectively, we get
$$
\int_0^{t/4} \int_{\mathbb{R}^2} W_{t-s}(x-y)f(s,y) dy ds\leq\frac{C}{t}\int_0^{t/4}(1+s)^{1-\kappa} ds+Ct^{2-2\kappa}\leq Ct^{1-\kappa},
$$
since $1<\kappa<2$.

For $s\geq t/4$, we have $\tau\leq3t/4$ and $f(s,y)\leq(t/4+|y|^2)^{-\kappa}$. The contribution from $\tau\leq\sqrt{t}$ is bounded by $Ct^{-\kappa}\int_0^{\sqrt{t}}\tau d\tau\leq Ct^{1-\kappa}$. For $\tau\geq\sqrt{t}$, we use the estimate
\begin{equation}\label{dyad}
\int_T^{2T}W_\tau(z) d\tau\leq C\quad(T>0, z\in\mathbb{R}^2).
\end{equation}
Indeed, if $|z|\geq2T$, then $W_\tau(z)=0$ for all $\tau\in[T,2T]$. For $|z|<2T$, using $\tau+|z|\geq T$, we obtain
$$
\int_T^{2T}W_\tau(z) d\tau\leq\frac{1}{2\pi\sqrt{T}}\int_{\max\{T,|z|\}}^{2T}(\tau-|z|)^{-1/2} d\tau\leq C.
$$
We cover $[\sqrt{t},3t/4]$ by at most $C\log t$ intervals of the form $[T,2T]$ with $T=2^j\sqrt{t}$, $j\geq0$. By \eqref{dyad} and \eqref{par}, the contribution of each interval is bounded by $C\int_{\mathbb{R}^2}(t/4+|y|^2)^{-\kappa} dy\leq Ct^{1-\kappa}$. Summing over $j$, we get $I\leq Ct^{1-\kappa}\log t\leq Ct^{-1/2-\beta}$.

\emph{Case 2. $t/2<r<t+R$.} Since $1+t+r\sim t$, $1+|t-r|\sim\Omega$ and $3/2-\kappa<-\beta$, it suffices to prove
\begin{equation}\label{B}
I\leq Ct^{-1/2} \Omega^{3/2-\kappa}.
\end{equation}
For $\varrho\leq t/8$, we first note that $|z|\geq r-\varrho\geq3t/8$. Setting $s^*=t-|z|$, we have $W_\tau(z)=0$ for $s\geq s^*$ and $W_\tau(z)\leq Ct^{-1/2}(s^*-s)^{-1/2}$ for $s<s^*$. By the triangle inequality,
\begin{equation}\label{sst}
\omega-\varrho\leq s^*\leq\omega+\varrho.
\end{equation}
On the support of $f$ we have $s\geq\varrho-R$. Integrating first in $s$, we bound the contribution from $|y|\leq t/8$ by $Ct^{-1/2}\int_{|y|\leq t/8}J(y) dy$, where
$$
J(y)=\int_{\max\{0,\varrho-R\}\leq s<s^*}(s^*-s)^{-1/2}(1+s+\varrho^2)^{-\kappa} ds.
$$
For $\varrho\leq\Omega/2$ and $\omega<1$, we have $\Omega=1$ and $s^*\leq3/2$ by \eqref{sst}, so $\int_{|y|\leq\Omega/2}J(y) dy\leq C$. If $\varrho\leq\Omega/2$ and $\omega\geq1$, then $\Omega=\omega$ and $\omega/2\leq s^*\leq3\omega/2$. Splitting the integral at $s=s^*/2$, we get
$$
J(y)\leq 2\omega^{-1/2}\int_0^{3\omega/4}(1+s+\varrho^2)^{-\kappa} ds+C\omega^{1/2}(\omega/4+\varrho^2)^{-\kappa}.
$$
Here $s^*-s\geq\omega/4$ on the first interval and $s\geq\omega/4$ on the second. Applying \eqref{par} and using $1<\kappa<2$, we derive
$$
\int_{|y|\leq\Omega/2}J(y) dy\leq C\omega^{-1/2}\int_0^{3\omega/4}(1+s)^{1-\kappa} ds+C\omega^{1/2}\omega^{1-\kappa}\leq C\Omega^{3/2-\kappa}.
$$

Next, let $\Omega/2<\varrho\leq t/8$ and denote by $\vartheta\in[-\pi,\pi]$ the angle between $x$ and $y$. If $J(y)\ne0$, then $\varrho-R<s^*$, i.e., $|z|<t+R-\varrho$. Squaring this inequality and using \eqref{uR}, we obtain
$$
2r\varrho(1-\cos\vartheta)<(t+R-\varrho)^2-(r-\varrho)^2=(\omega+R)(t+R+r-2\varrho)\leq3(1+R)\Omega t.
$$
Since $r\geq t/2$ and $1-\cos\vartheta\geq2\vartheta^2/\pi^2$, it follows that $|\vartheta|\leq C(\Omega/\varrho)^{1/2}$. Moreover, if $J(y)\ne0$, the interval of integration has length at most $s^*-\varrho+R\leq\omega+R\leq(1+R)\Omega$ by \eqref{sst} and \eqref{uR}. Integrating $(s^*-s)^{-1/2}$ over this interval, we obtain $J(y)\leq C\Omega^{1/2}\varrho^{-2\kappa}$. Passing to polar coordinates, we get
$$
\int_{\Omega/2<|y|\leq t/8}J(y) dy\leq C\Omega\int_{\Omega/2}^\infty\varrho^{1/2-2\kappa} d\varrho\leq C\Omega^{5/2-2\kappa}\leq C\Omega^{3/2-\kappa},
$$
where the last inequality follows from $\kappa>1$ and $\Omega\geq1$.

It remains to consider $\varrho>t/8$. Using $f(s,y)\leq Ct^{-2\kappa}$ and changing variables to $(\tau,z)=(t-s,x-y)$, we bound this contribution by $Ct^{-2\kappa}M$, where
$$
M=\iint_E W_\tau(z) dz d\tau,\quad E=\{(\tau,z):0<\tau\leq t, 0<|z|<\tau, |x-z|\leq t+R-\tau\}.
$$
For $(\tau,z)\in E$, put $\ell=|z|$, $h=\tau-\ell$ and let $\vartheta\in[-\pi,\pi]$ be the angle between $x$ and $z$. From $r-\ell\leq|x-z|\leq t+R-\tau$ we deduce that $0<h\leq\omega+R\leq(1+R)\Omega$. Moreover, by \eqref{uR},
$$
2r\ell(1-\cos\vartheta)\leq(t+R-\tau)^2-(r-\ell)^2=(\omega+R-h)(t+R-\tau+r-\ell)\leq3(1+R) \Omega t,
$$
which implies $|\vartheta|\leq C(\Omega/\ell)^{1/2}$. Since $W_\tau(z)\leq h^{-1/2}\ell^{-1/2}$, integrating in polar coordinates and replacing $\tau$ by $h$, we obtain
$$
M\leq C\int_0^t\ell\Big(\frac{\Omega}{\ell}\Big)^{1/2}\ell^{-1/2} d\ell\int_0^{(1+R)\Omega}h^{-1/2} dh\leq C t \Omega.
$$
As $1\leq\Omega\leq t$ and $\kappa>1$, we have
$$
Ct^{-2\kappa}M\leq Ct^{1-2\kappa}\Omega=Ct^{-1/2}\Omega^{3/2-\kappa} t^{3/2-2\kappa}\Omega^{\kappa-1/2}\leq Ct^{-1/2}\Omega^{3/2-\kappa}.
$$
Combining the estimates for $\varrho\leq t/8$ and $\varrho>t/8$, we arrive at \eqref{B}.
\end{proof}

\subsection{The homogeneous solutions}

\begin{lemma}\label{data}
Let $R\geq1$ and let $u_0,u_1,v_0,v_1\in C_c^\infty(\mathbb{R}^2)$ be supported in $B_R$. Then, for all $t\geq0$ and $x\in\mathbb{R}^2$, the homogeneous solutions in \eqref{free} satisfy
$$
|u^0(t,x)|\leq C(1+t+r^2)^{-1},\quad |v^0(t,x)|\leq C(1+t+r)^{-1/2}(1+|t-r|)^{-1/2},
$$
where $C>0$ depends only on $R$ and the data.
\end{lemma}
\begin{proof}
For $0\leq t\leq1$, the estimates follow from continuity and the support condition $r\leq R+1$. For $t\geq1$, applying \eqref{dK} to \eqref{free}, we get $|v^0|\leq CW_t*\mathbf{1}_{B_R}$ and $|u^0|\leq CD_t*\mathbf{1}_{B_R}$. Lemma \ref{disc} with $\ell=R$ gives the bound for $v^0$. Since $|x-y|^2\geq r^2/2-R^2$ for $|y|\leq R$, we obtain from Lemma \ref{Dup} and \eqref{mass} that
$$
(D_t*\mathbf{1}_{B_R})(x)\leq\frac{\pi R^2}{t}e^{R^2/4}e^{-r^2/(8t)}+2te^{-t/4}\mathbf{1}_{r\leq t+R}.
$$
The first term is bounded by $C(t+r^2)^{-1}$ since $(1+\sigma)e^{-\sigma/8}$ is bounded for $\sigma\geq0$. On the support of the second term, we have $(1+t+r^2)te^{-t/4}\leq C(1+t)^2te^{-t/4}\leq C$. This proves the estimate for $u^0$.
\end{proof}

\section{Global existence}\label{exist}

To choose the exponents in Propositions \ref{damped} and \ref{wave}, we first rewrite the condition $q>q_c(p)$ in Theorem \ref{main}\textup{(A)} as
\begin{equation}\label{neg}
pq a_0(p)>p+1+2a_0(p).
\end{equation}

\begin{lemma}\label{choice}
Let $\Gamma(p,q)<0$ and $\delta>0$. Then there exist $\alpha\geq a_0(p)-\delta$ and $\beta\geq b_0(p,q)-\delta$ satisfying
\begin{equation}\label{ab}
0<\alpha<\min\Big\{1, \frac{p}{4}, \frac{1}{2}\Big(\frac{p}{2}+p\beta-1\Big)\Big\},\quad\beta\leq\frac{1}{2},
\end{equation}
such that $\kappa=q\alpha$ and $\beta$ satisfy either \textup{(i)} or \textup{(ii)} of Proposition \ref{wave}.
\end{lemma}
\begin{proof}
We write $a_0=a_0(p)$ and $b_0=b_0(p,q)$. If $q a_0>2$, we take $\beta=b_0=1/2$ and $\max\{2/q,a_0-\delta\}<\alpha<a_0$. Then the minimum in \eqref{ab} equals $a_0$ and $q\alpha>2$, so Proposition \ref{wave}\textup{(i)} applies.

Suppose now that $q a_0\leq2$. If $p\leq2$, then $2a_0=p-1$ and \eqref{neg} gives $pq a_0>2p$, a contradiction. Hence, $p>2$, $a_0=\min\{1,p/4\}$ and $b_0=q a_0-3/2$. Since $q a_0>1$ by \eqref{neg}, we may choose
$$
0<d<\min\left\{\frac{\delta}{q+1}, a_0-\frac{1}{q}, \frac{-\Gamma(p,q)}{p(q+1)-2}\right\}
$$
and set $\alpha=a_0-d$, $\kappa=q\alpha$ and $\beta=\kappa-3/2-d=b_0-(q+1)d$. By the choice of $d$, we have $1<\kappa<2$, $\beta<\kappa-3/2$ and
$$
\frac{p}{2}+p\beta-1-2\alpha =-\Gamma(p,q)-\big(p(q+1)-2\big)d>0.
$$
This proves \eqref{ab} and verifies the assumptions of Proposition \ref{wave}\textup{(ii)}. Moreover, $(q+1)d<\delta$ implies $\alpha>a_0-\delta$ and $\beta>b_0-\delta$.
\end{proof}

\begin{proof}[Proof of Theorem \ref{main}\textup{(A)}]
Let $\alpha,\beta$ be as in Lemma \ref{choice} and take $R\geq1$ such that the data are supported in $B_R$. We denote by $X$ the space of all $(u,v)\in C([0,\infty)\times\mathbb{R}^2)^2$ such that $u(t,x)=v(t,x)=0$ for $|x|>t+R$ and $\|(u,v)\|=\|u\|_1+\|v\|_2<\infty$, where
$$
\|u\|_1=\sup_{t,x}(1+t+|x|^2)^\alpha|u(t,x)|,\quad\|v\|_2=\sup_{t,x}(1+t+|x|)^{1/2}(1+|t-|x||)^\beta|v(t,x)|.
$$
With this norm, $X$ is a Banach space since multiplication by the two weights maps $X$ isometrically onto a closed subspace of $C_b([0,\infty)\times\mathbb{R}^2)^2$ with the sum norm. For $(u,v)\in X$, we define
$$
\Phi(u,v)=\big(\varepsilon u^0+I_D[|v|^p], \varepsilon v^0+I_W[|u|^q]\big).
$$
By Lemma \ref{duh} and \eqref{free}, $\Phi(u,v)$ is continuous and satisfies $\Phi(u,v)(t,x)=(0,0)$ for $|x|>t+R$. Since $\alpha<1$ and $\beta\leq1/2$, Lemma \ref{data} gives $\|(u^0,v^0)\|\leq C_0$.

For $\|(u,v)\|,\|(\bar{u},\bar{v})\|\leq N$, we claim that
\begin{equation}\label{diff}
\big\|I_D[|v|^p-|\bar{v}|^p]\big\|_1\leq C_1N^{p-1}\|v-\bar{v}\|_2,\quad\big\|I_W[|u|^q-|\bar{u}|^q]\big\|_2\leq C_1N^{q-1}\|u-\bar{u}\|_1.
\end{equation}
Indeed, using $\big||a|^p-|b|^p\big|\leq p\max\{|a|,|b|\}^{p-1}|a-b|$ and the analogous inequality for $q$, we obtain
\begin{align*}
\big||v|^p-|\bar{v}|^p\big| \leq& pN^{p-1}\|v-\bar{v}\|_2(1+t+|x|)^{-p/2}(1+|t-|x||)^{-p\beta},\\
\big||u|^q-|\bar{u}|^q\big| \leq& qN^{q-1}\|u-\bar{u}\|_1(1+t+|x|^2)^{-q\alpha}.
\end{align*}
By the definition of $X$, both differences satisfy the support condition in Propositions \ref{damped} and \ref{wave}. For $\mu=p/2$ and $\gamma=p\beta$, we deduce from \eqref{ab} that $\mu+\gamma-1>2\alpha>0$ and $\alpha<\min\{1,\mu/2\}$. Applying Proposition \ref{damped} to the first difference and Proposition \ref{wave} with $\kappa=q\alpha$ to the second, we arrive at \eqref{diff} with $C_1$ independent of $N$.

Choose $\varepsilon_0>0$ such that $C_1((2C_0\varepsilon_0)^{p-1}+(2C_0\varepsilon_0)^{q-1})\leq1/2$. For $0<\varepsilon\leq\varepsilon_0$, put $N=2C_0\varepsilon$. By \eqref{diff}, the Lipschitz constant of $\Phi$ on the closed ball of radius $N$ is at most $1/2$. Taking $\bar{u}=\bar{v}=0$ in \eqref{diff}, we get
$$
\|\Phi(u,v)\|\leq C_0\varepsilon+C_1(N^{p-1}+N^{q-1})N\leq N.
$$
By Banach's fixed point theorem, we obtain a global mild solution satisfying
$$
|u|\leq2C_0\varepsilon(1+t+|x|^2)^{-\alpha},\quad|v|\leq2C_0\varepsilon(1+t+|x|)^{-1/2}(1+|t-|x||)^{-\beta}.
$$
Since $\alpha\geq a_0(p)-\delta$ and $\beta\geq b_0(p,q)-\delta$, these estimates yield \eqref{decay}. Uniqueness among continuous mild solutions follows from Lemma \ref{uniq}. By Corollary \ref{equiv}, $(u,v)$ is also a global weak solution.
\end{proof}

\section{Nonexistence and finite-time blow-up}\label{nonex}

Let $u_0=v_0=0$, $u_1,v_1\geq0$ and $v_1\not\equiv0$. Suppose that a global weak solution $(u,v)$ exists for some $\varepsilon>0$. The estimates in Sections \ref{lower} and \ref{upper} hold for all $p,q>1$ and lead to a contradiction if $\Gamma(p,q)\geq0$.

All pointwise inequalities hold almost everywhere. The constants may depend on $p,q,u_1,v_1$ and, unless indicated, on $\varepsilon$. By Corollary \ref{equiv} and the nonnegativity of the kernels and the initial velocities, we have $u,v\geq0$ and
\begin{equation}\label{pos}
u\geq I_D[v^p],\quad v\geq\varepsilon W_t*v_1,\quad v\geq I_W[u^q].
\end{equation}

\subsection{Pointwise lower bounds}\label{lower}

\begin{lemma}\label{Klow}
\begin{enumerate}[label=\textup{(\alph*)}]
\item There exists a constant $c>0$ such that $D_{t-s}(x-y)\geq c/t$ for all $t>16$, $|x|\leq\sqrt{t}$, $0\leq s\leq\sqrt{t}$ and $|y|\leq s$.
\item Let $s\geq1$, $|y|\leq\sqrt{s}$ and $t-r\geq4s$. Then $s<t$, $|x-y|<t-s$ and $W_{t-s}(x-y)\geq\frac{1}{2\pi}(t+r)^{-1/2}(t-r)^{-1/2}$.
\end{enumerate}
\end{lemma}
\begin{proof}
\textup{(a)} For $|z|<\tau$, set $\varrho=\sqrt{\tau^2-|z|^2}$. Using $\tau-\varrho=|z|^2/(\tau+\varrho)\leq|z|^2/\tau$ and $\cosh(\varrho/2)\geq e^{\varrho/2}/2$, we obtain
$$
D_\tau(z)\geq\frac{e^{(\varrho-\tau)/2}}{4\pi\varrho}\geq\frac{1}{4\pi\tau}e^{-|z|^2/(2\tau)}.
$$
Taking $\tau=t-s$ and $z=x-y$, we have $t/2\leq\tau\leq t$ and $|z|\leq2\sqrt{t}<t/2$ for $t>16$. Thus, $|z|^2/(2\tau)\leq4$ and $D_\tau(z)\geq e^{-4}/(4\pi t)$.

\textup{(b)} Since $t-r\geq4s$ and $s\geq1$, we get $s<t$ and $|y|\leq\sqrt{s}\leq s$. Writing $\sigma=t-r$, we have
\begin{align*}
t-s-|x-y|\geq& t-s-r-|y|\geq\sigma-2s>0,\quad t-s-|x-y|\leq t-s-r+|y|\leq\sigma, \\
t-s+|x-y|\leq& t-s+r+|y|\leq t+r.
\end{align*}
It follows that $0<(t-s)^2-|x-y|^2\leq(t+r)\sigma$, which gives the lower bound for $W_{t-s}$.
\end{proof}

For $t>16$ and $|x|\leq\sqrt{t}$, we restrict the integral in $I_D[v^p]$ to $0\leq s\leq\sqrt{t}$ and $|y|\leq s$. By \eqref{pos} and Lemma \ref{Klow}\textup{(a)}, we deduce that
\begin{equation}\label{uM}
u(t,x)\geq\frac{c}{t}\int_0^{\sqrt{t}}M(s) ds,\quad M(s):=\int_{|y|\leq s}v(s,y)^p dy.
\end{equation}

\begin{lemma}\label{first}
Let $a=a_0(p)$. There exist $T_1\geq64$ and $c>0$, independent of $\varepsilon$, such that
$$
u(t,x)\geq c\varepsilon^p t^{-a} \begin{cases}
\log t,&p=2 \text{ or } p=4,\\
1,&p\notin\{2,4\},
\end{cases}
\quad \text{ for } t\geq T_1 \text{ and } |x|\leq\sqrt{t}.
$$
\end{lemma}
\begin{proof}
Choose $R\geq1$ such that $\operatorname{supp} v_1\subset B_R$ and put $\sigma_0=2R$. If $t-r\geq\sigma_0$ and $|y|\leq R$, then $t-|x-y|\sim t-r$ and $t+|x-y|\sim t+r$. Since $v_1\geq0$ and $\int_{\mathbb{R}^2}v_1(y) dy>0$, Poisson's formula gives
$$
v^0(t,x)=\frac{1}{2\pi}\int_{B_R} \frac{v_1(y)}{\sqrt{t^2-|x-y|^2}} dy \sim (t+r)^{-1/2}(t-r)^{-1/2} \quad(t-r\geq\sigma_0).
$$
Recall the definition of $M_0(s)$ in Section \ref{heur} and let $s\geq4\sigma_0$. We use the preceding estimate on $s/2\leq|y|\leq s-\sigma_0$ for the lower bound and Lemma \ref{data} on $|y|\leq s+R$ for the upper bound. Passing to polar coordinates with $\sigma=s-|y|$, we obtain
$$
s^{1-p/2}\int_{\sigma_0}^{s/2}\sigma^{-p/2} d\sigma \lesssim \int_{|y|\leq s}|v^0(s,y)|^p dy \leq M_0(s) \lesssim s^{1-p/2}\int_{-R}^{s}(1+|\sigma|)^{-p/2} d\sigma.
$$
The two integrals in $\sigma$ are of order $s^{1-p/2}$ for $p<2$, $\log s$ for $p=2$ and $1$ for $p>2$. Since $v\geq\varepsilon v^0$ by \eqref{pos}, we deduce that
$$
M(s)\geq c\varepsilon^p \begin{cases}
s^{2-p},&1<p<2,\\
\log s,&p=2,\\
s^{1-p/2},&p>2.
\end{cases}
$$
Set $T_1=64\sigma_0^2$ and let $t\geq T_1$. For $1<p<4$, we restrict the time integral in \eqref{uM} to $[\sqrt{t}/2,\sqrt{t}]$. In view of \eqref{Gamma}, we obtain $u(t,x)\geq c\varepsilon^p t^{-a}$ for $p\ne2$ and $u(t,x)\geq c\varepsilon^p t^{-1/2}\log t$ for $p=2$. If $p=4$, the additional logarithm follows from $\int_{4\sigma_0}^{\sqrt{t}}s^{-1} ds\gtrsim\log t$. For $p>4$, integrating over $[4\sigma_0,8\sigma_0]$ gives $u(t,x)\geq c\varepsilon^p t^{-1}$.
\end{proof}

\begin{lemma}\label{utov}
Let $S\geq1$, $m\geq0$ and $\alpha\in\mathbb{R}$. Assume that $u(s,y)\geq m s^{-\alpha}$ for $s\geq S$ and $|y|\leq\sqrt{s}$. Then
\begin{equation}\label{uv1}
v(t,x)\geq\frac{1}{2} m^q(t+r)^{-1/2}\sigma^{-1/2}\int_S^{\sigma/4}s^{1-\alpha q} ds \quad \text{ for } \sigma\geq4S,
\end{equation}
and
\begin{equation}\label{uv2}
v(t,x)\geq c_{\alpha q} m^q(t+r)^{-1/2}\sigma^{\frac{3}{2}-\alpha q} \quad \text{ for } \sigma\geq8S,
\end{equation}
where $\sigma=t-r$ and $c_{\alpha q}>0$ depends only on $\alpha q$.
\end{lemma}
\begin{proof}
Applying Lemma \ref{Klow}\textup{(b)} in \eqref{pos} for $S\leq s\leq\sigma/4$ and $|y|\leq\sqrt{s}$, we obtain \eqref{uv1} since $|B_{\sqrt{s}}|=\pi s$. If $\sigma\geq8S$, we restrict the integral to $[\sigma/8,\sigma/4]$. Setting $s=\sigma z$, we get \eqref{uv2} with $c_{\alpha q}=\frac{1}{2}\int_{1/8}^{1/4}z^{1-\alpha q} dz$.
\end{proof}

\begin{remark} \label{loss}
Let $\Gamma(p,q)<0$ and consider the global mild solution in Theorem \ref{main}\textup{(A)} with the data fixed at the beginning of this section. By continuity, the bounds in \eqref{pos} and Lemma \ref{first} hold pointwise. For $p=2$ or $p=4$, the factor $\log t$ in the lower bound for $u(t,0)$ shows that we cannot take $\delta=0$ in the estimate for $u$ in \eqref{decay}.

Let $a=a_0(p)$ and assume that $qa\leq2$. To see why the loss cannot be removed from the estimate for $v$, we consider $v(t,0)$ for large $t$ and put $\tau=t-s$. If $2\sqrt{t}\leq\tau\leq t/2$ and $|y|\leq\sqrt{s}$, then $s\geq t/2$, $|y|<\tau$ and $W_\tau(y)\geq(2\pi\tau)^{-1}$. By \eqref{pos} and Lemma \ref{first}, we obtain
$$
v(t,0)\geq c\varepsilon^{pq}\int_{2\sqrt{t}}^{t/2} \frac{(t-\tau)^{1-qa}}{\tau} d\tau \geq c'\varepsilon^{pq}t^{1-qa}\log t.
$$
Since $-1/2-b_0(p,q)=1-qa$, setting $\delta=0$ in \eqref{decay} would give $v(t,0)\leq C\varepsilon(1+t)^{1-qa}$. For fixed small $\varepsilon>0$, this contradicts the lower bound as $t\to\infty$.
\end{remark}

\subsection{An integral upper bound}\label{upper}

\begin{lemma}
Let $\theta=\frac{pq-q-2}{pq-1}<1$. Then there exists a constant $C>0$ such that
\begin{equation}\label{upb}
\int_0^{T/2} \int_{|x|\leq\frac{1}{2}\sqrt{T}}u^q dx dt\leq C T^\theta \quad \text{ for all } T\geq1.
\end{equation}
Consequently, if $T\geq1$, $m\geq0$, $\alpha\in\mathbb{R}$ and $u(t,x)\geq m t^{-\alpha}$ for $T\leq t\leq2T$, $|x|\leq\sqrt{t}$, then
\begin{equation}\label{comp}
m^q T^{2-\alpha q}\leq C_\alpha T^\theta,
\end{equation}
where $C_\alpha$ is independent of $T$ and $m$.
\end{lemma}
\begin{proof}
Let $\eta\in C^\infty([0,\infty))$ be nonincreasing, with $\eta=1$ on $[0,1/2]$ and $\eta=0$ on $[1,\infty)$. We take an integer $k\geq2\max\{p/(p-1),q/(q-1)\}$ and set $\psi(t,x)=\eta(t/T)\eta(|x|/\sqrt{T})$ and $\varphi=\psi^k$. Then $\varphi\in C_c^\infty([0,\infty)\times\mathbb{R}^2)$, $\varphi_t(0,\cdot)=0$ and $|\operatorname{supp}\varphi|\leq\pi T^2$. Since $T\geq1$ and $0\leq\psi\leq1$, we have
$$
|\varphi_{tt}|+|\Delta\varphi|+|\varphi_t|\leq CT^{-1}\psi^{k-2}\leq CT^{-1}\min\{\varphi^{1/p},\varphi^{1/q}\},
$$
where we used $k-2\geq\max\{k/p,k/q\}$. Put $I_u=\iint_Q u^q\varphi dx dt$ and $I_v=\iint_Q v^p\varphi dx dt$. Taking $\varphi$ as a test function in \eqref{W2} and \eqref{W1}, we may drop the nonnegative terms involving $v_1$ and $u_1$. By H\"older's inequality, we obtain
\begin{align*}
I_u \leq& CT^{-1}\iint_Q v \varphi^{1/p} dx dt\leq CT^{-1}(\pi T^2)^{1-1/p}I_v^{1/p}\leq CT^{1-2/p}I_v^{1/p},\\
I_v \leq& CT^{-1}\iint_Q u \varphi^{1/q} dx dt\leq CT^{-1}(\pi T^2)^{1-1/q}I_u^{1/q}\leq CT^{1-2/q}I_u^{1/q}.
\end{align*}
Substituting the second estimate into the first, we get $I_u\leq CT^{1-1/p-2/(pq)}I_u^{1/(pq)}$. As $I_u<\infty$ and $pq>1$, it follows that $I_u\leq CT^\theta$. This proves \eqref{upb} since $\varphi=1$ on $[0,T/2]\times B_{\sqrt{T}/2}$.

Replacing $T$ by $4T$ in \eqref{upb} and using $u\geq c_\alpha mT^{-\alpha}$ on $[T,2T]\times B_{\sqrt{T}}$, we deduce that
$$
c_\alpha m^qT^{2-\alpha q}\leq\int_T^{2T} \int_{B_{\sqrt{T}}}u^q dx dt\leq C(4T)^\theta,
$$
which gives \eqref{comp}.
\end{proof}

\subsection{The subcritical case \texorpdfstring{$\Gamma(p,q)>0$}{Gamma > 0}}\label{subcritical}

\begin{lemma}\label{turn}
Let $f$ be given by \eqref{f}. Assume that $u(t,x)\geq c't^{-\alpha}$ for $t\geq T'$ and $|x|\leq\sqrt{t}$, where $c'>0$, $T'\geq1$ and $\alpha\in\mathbb{R}$. Then there exist $c''>0$ and $T''\geq1$ such that $u(t,x)\geq c''t^{-f(\alpha)}$ for $t\geq T''$ and $|x|\leq\sqrt{t}$.
\end{lemma}
\begin{proof}
For $s\geq16T'$ and $|y|\leq s/2$, we have $s-|y|\geq8T'$ and $s\pm|y|\sim s$. Applying \eqref{uv2} with $S=T'$ and $m=c'$, we obtain $v(s,y)\geq cs^{1-\alpha q}$. Hence,
$$
M(s)\geq\int_{|y|\leq s/2}v(s,y)^p dy\geq cs^{2+p-pq\alpha}.
$$
For $t\geq T''=(32T')^2$, we have $\sqrt{t}/2\geq16T'$. Using the lower bound for $M(s)$ on $[\sqrt{t}/2,\sqrt{t}]$ in \eqref{uM}, we arrive at
$$
u(t,x)\geq\frac{c}{t}\int_{\sqrt{t}/2}^{\sqrt{t}}s^{2+p-pq\alpha} ds=c''t^{-1+(3+p-pq\alpha)/2}=c''t^{-f(\alpha)}
$$
for $|x|\leq\sqrt{t}$.
\end{proof}

\begin{proof}[Proof of Theorem \ref{main}\textup{(B)} for $\Gamma(p,q)>0$]
Put $\alpha_0=a_0(p)$ and $\alpha_{j+1}=f(\alpha_j)$. By Lemmas \ref{first} and \ref{turn}, for each $j\geq0$ we obtain constants $c_j>0$ and $T_j'\geq1$ such that
\begin{equation}\label{low}
u(t,x)\geq c_j t^{-\alpha_j}\quad(t\geq T_j', |x|\leq\sqrt{t}).
\end{equation}

From \eqref{Gamma} and \eqref{f}, we have $\alpha_1-\alpha_0=-\Gamma(p,q)/2$ and $\alpha_{j+1}-\alpha_j=(pq/2)(\alpha_j-\alpha_{j-1})$ for $j\geq1$. Summing these differences, we get
$$
\alpha_j=a_0(p)-\frac{\Gamma(p,q)}{2} \sum_{k=0}^{j-1}\left(\frac{pq}{2}\right)^k.
$$
If $pq\geq2$, then $\alpha_j\to-\infty$ since $\Gamma(p,q)>0$. If $pq<2$, the geometric series gives $\alpha_j\to(p+1)/(pq-2)<0$. In either case, we may fix $J$ with $\alpha_J<0$. Applying \eqref{comp} to \eqref{low} with $m=c_J$ and $\alpha=\alpha_J$, we deduce that
$$
c_J^q T^{2-\alpha_Jq}\leq C_{\alpha_J} T^\theta\quad(T\geq T_J').
$$
Letting $T\to\infty$ gives a contradiction since $2-\alpha_Jq>2>\theta$.
\end{proof}

\subsection{The critical case \texorpdfstring{$\Gamma(p,q)=0$}{Gamma = 0}}\label{critical}

Let $a=a_0(p)$ and $P=pq$. Since $\Gamma(p,q)=0$, we have $f(a)=a$ and $P=2+(p+1)/a$. Thus, the iteration in Lemma \ref{turn} does not change the power of $t$. To obtain a logarithmic factor, we distinguish three cases according to \eqref{qc}.
\begin{equation}\label{table}
\begin{cases}
1<p\leq2, \quad aq=2, \quad P=\frac{4p}{p-1}\geq8,\\
2<p\leq4, \quad aq=\frac{3}{2}+\frac{1}{p}, \quad P=6+\frac{4}{p}\geq7,\\
p>4, \quad aq=1+\frac{3}{p}, \quad P=p+3>7.
\end{cases}
\end{equation}
Let $T_1$ be as in Lemma \ref{first}. For $T\geq T_1$, we write the lower bound for $u$ in the form $u(t,x)\geq w(T)t^{-a}$ for $t\geq T$ and $|x|\leq\sqrt{t}$, where
$$
w(T)=\operatorname*{ess\,inf}_{\substack{t\geq T, |x|\leq\sqrt{t}}} t^a u(t,x).
$$
The function $w$ is nondecreasing since the sets in the essential infimum decrease with $T$. Lemma \ref{first} gives $w(T)\geq c\varepsilon^p>0$, while $u\in L^q([T,2T]\times B_{\sqrt{T}})$ implies $w(T)<\infty$.

\begin{lemma}\label{oneturn}
There exist $c_1>0$ and $T_0\geq T_1^4$ such that
\begin{equation}\label{one}
w(T)\geq c_1 (\log T) w(T^{1/4})^P\quad(T\geq T_0).
\end{equation}
\end{lemma}
\begin{proof}
Let $T_0=\max\{T_1^4,32^8\}$ and $T\geq T_0$. Set $S=T^{1/4}$ and $m=w(S)$. Then $S\geq T_1$ and $\sqrt{t}\geq S^2\geq1024S$ for $t\geq T$. By definition, $u(s,y)\geq ms^{-a}$ for $s\geq S$ and $|y|\leq\sqrt{s}$. We use Lemma \ref{utov} with $\alpha=a$ and $\sigma=s-|y|$ to estimate $M(s)$ from below in \eqref{uM} for $t\geq T$ and $|x|\leq\sqrt{t}$. The constants below are independent of $T$ and $m$.

\emph{Case $1<p\leq2$.} Since $aq=2$ by \eqref{table}, we obtain from \eqref{uv1} that
$$
v(s,y)\geq cm^q(s+|y|)^{-1/2}\sigma^{-1/2}\log\frac{\sigma}{4S}\quad(\sigma\geq4S).
$$
For $\sqrt{t}/2\leq s\leq\sqrt{t}$ and $|y|\leq s/2$, we have $\sigma\geq s/2\geq\sqrt{t}/4\geq4S$. Integrating $v^p$ over this disc gives $M(s)\geq cm^Ps^{2-p}(\log(\sqrt{t}/(16S)))^p$. Inserting this estimate into \eqref{uM}, we get
$$
u(t,x)\geq c m^P t^{-1+\frac{3-p}{2}}\Big(\log\frac{\sqrt{t}}{16S}\Big)^p=c m^P t^{-a}\Big(\log\frac{\sqrt{t}}{16S}\Big)^p.
$$

\emph{Case $2<p\leq4$.} Since $3/2-aq=-1/p$, \eqref{uv2} gives $v(s,y)^p\geq cm^P(s+|y|)^{-p/2}\sigma^{-1}$ for $\sigma\geq8S$. For $\sqrt{t}/2\leq s\leq\sqrt{t}$, we restrict the radial integration to $8S\leq\sigma\leq s/2$. As $s/2\geq256S$ and $|y|=s-\sigma\geq s/2$, we derive
$$
M(s)\geq c m^Ps^{-p/2}\int_{8S}^{s/2}\sigma^{-1} 2\pi(s-\sigma) d\sigma\geq c m^Ps^{1-p/2}\log\frac{s}{16S}\geq c m^Ps^{1-p/2}\log\frac{\sqrt{t}}{32S}.
$$
Substituting this bound into \eqref{uM} and using
$$
\int_{\sqrt{t}/2}^{\sqrt{t}}s^{1-p/2} ds=t^{1-p/4}\int_{1/2}^1 z^{1-p/2} dz,
$$
we obtain $u(t,x)\geq c m^P t^{-p/4}\log(\sqrt{t}/(32S))$. For $p=4$, the integral in $z$ equals $\log 2$, so the factor $\log(\sqrt{t}/(32S))$ comes from the integration in $\sigma$.

\emph{Case $p>4$.} Here $3/2-aq=1/2-3/p$. By \eqref{uv2}, $v(s,y)^p\geq cm^P(s+|y|)^{-p/2}\sigma^{p/2-3}$ for $\sigma\geq8S$. For $16S\leq s\leq\sqrt{t}$ and $|y|\leq s/2$, we have $8S\leq s/2\leq\sigma\leq s$. Hence, $v(s,y)^p\geq cm^Ps^{-3}$ and $M(s)\geq cm^Ps^{-1}$. Since $a=1$, we deduce from \eqref{uM} that
$$
u(t,x)\geq\frac{c m^P}{t}\int_{16S}^{\sqrt{t}}\frac{ ds}{s}=c m^P t^{-a}\log\frac{\sqrt{t}}{16S}.
$$

In all three cases, $\sqrt{t}/(32S)\geq T^{1/4}/32\geq T^{1/8}$ since $T\geq32^8$. Using also $(\log T)^p\geq\log T$ in the first case, we obtain $t^au(t,x)\geq c_1(\log T)m^P$. Taking the essential infimum over $t\geq T$ and $|x|\leq\sqrt{t}$ yields \eqref{one}.
\end{proof}

\begin{proof}[Proof of Theorem \ref{main}\textup{(B)} for $\Gamma(p,q)=0$]
For $T\geq T_0$, we have $T^{1/4}\geq T_1$. By \eqref{one} and the monotonicity of $w$, we obtain $w(T)\geq c_1(\log T)w(T_1)^P\to\infty$ as $T\to\infty$, since $w(T_1)>0$. Choose $T_2\geq T_0$ such that $w(T_2)\geq e$ and $c_1\log T_2\geq1$. For $T^{(j)}=T_2^{4^j}$, we claim that
\begin{equation}\label{growth}
w(T^{(j)})\geq\exp(P^j)\quad(j\geq0).
\end{equation}
The case $j=0$ follows from the choice of $T_2$. Since $(T^{(j+1)})^{1/4}=T^{(j)}$, we obtain from \eqref{one} that $w(T^{(j+1)})\geq w(T^{(j)})^P$. This proves \eqref{growth} by induction.

Applying \eqref{comp} with $T=T^{(j)}$, $\alpha=a$ and $m=w(T^{(j)})$, we get $\exp(qP^j)\leq C_a(T^{(j)})^{\theta+aq-2}$, where $C_a$ is independent of $j$. Taking logarithms and dividing by $4^j$, we arrive at
$$
q\left(\frac{P}{4}\right)^j\leq\frac{\log C_a}{4^j}+(\theta+aq-2)\log T_2\quad(j\geq0).
$$
This is impossible as $j\to\infty$, since $P\geq7$ by \eqref{table} and the right-hand side has a finite limit.
\end{proof}

\begin{proof}[Proof of Corollary \ref{blowup}]
By Lemma \ref{local}, there exists a unique maximal mild solution on $[0,T_m)$. If $T_m=\infty$, this solution is a global weak solution by Corollary \ref{equiv}, in contradiction with Theorem \ref{main}\textup{(B)}. Hence, $T_m<\infty$.

Choose $R>0$ such that the data are supported in $B_R$. By Lemma \ref{uniq}, we have $u(t,x)=v(t,x)=0$ for $|x|>t+R$. Hence, continuity on $[0,T]\times B_{T+R}$ implies boundedness on $[0,T]\times\mathbb{R}^2$ for every $T<T_m$. Since $|u|+|v|$ is unbounded on $[0,T_m)\times\mathbb{R}^2$ by Lemma \ref{local}, the stated limit superior is infinite.
\end{proof}

\section*{Acknowledgments}
The author gratefully acknowledges the financial support of the Banking Academy of Vietnam. The author also thanks Son Hai Vu for helpful discussions. \medskip

\textbf{Conflict of interest:} The author declares that there is no conflict of interest.\medskip

\textbf{Data Availability Statement:} No data were generated or analyzed in this study.

\end{document}